\documentclass[a4paper]{amsart}
\usepackage{amssymb}
\usepackage{amscd}
\usepackage{amsthm}
\usepackage{amsmath}
\usepackage{latexsym}
\usepackage{hyperref}
\usepackage[all]{xy}
\usepackage[utf8]{inputenc}

\usepackage{tikz-cd}

\usepackage{amsfonts}

\usepackage{booktabs}
\usepackage{multirow}
\usepackage{colortbl}

\usepackage{hyperref}
\usepackage{graphicx}
\usepackage[table]{}

\theoremstyle{plain}
\newtheorem{theorem}{Theorem}
\newtheorem{corollary}[theorem]{Corollary}
\newtheorem{lemma}[theorem]{Lemma}

\theoremstyle{definition}
\newtheorem{definition}[theorem]{Definition}
\newtheorem{example}[theorem]{Example}
\newtheorem{construction}[theorem]{Construction}

\theoremstyle{remark}

\newtheorem{remark}{Remark}

\numberwithin{theorem}{section}

\newcommand{\card}{\mbox{\rm{card\,}}}

\newcommand{\chr}{\mbox{\rm{char\,}}}

\newcommand{\End}[2]{\mbox{\rm{End}}_{#1}(#2)}

\newcommand{\Soc}[1]{\mbox{\rm{Soc}}(#1)}

\newcommand{\dom}{\mbox{\rm{dom\,}}}

\newcommand{\Dim}[2]{\mbox{\rm{dim}}_{#1}(#2)}

\newcommand{\F}{\mathbb{F}}

\makeatletter
\DeclareRobustCommand\bigop[2][1]{%
  \mathop{\vphantom{\sum}\mathpalette\bigop@{{#2}{#1}}}\slimits@
}
\newcommand{\bigop@}[2]{\bigop@@#1#2}
\newcommand{\bigop@@}[3]{%
  \vcenter{%
    \sbox\z@{$#1\sum$}%
    \hbox{\resizebox{#3\dimexpr\ifx#1\displaystyle.9\fi\dimexpr\ht\z@+\dp\z@}{!}{$\m@th#2$}}%
  }%
}
\makeatother

\begin{document}

\title{Conormed multiplicative bases in semiartinian regular algebras}

\author{Kateřina Fuková}
\address{Charles University, Faculty of Mathematics
and Physics, Department of Algebra \\
Sokolovsk\'{a} 83, 186 75 Prague 8, Czech Republic}
\email{fukova@karlin.mff.cuni.cz}
\author{Jan Trlifaj}
\address{Charles University, Faculty of Mathematics
and Physics, Department of Algebra \\
Sokolovsk\'{a} 83, 186 75 Prague 8, Czech Republic}
\email{trlifaj@karlin.mff.cuni.cz}

\begin{abstract} We continue the study of semiartinian von Neumann regular $K$-algebras $R$ with primitive factors artinian started in \cite{FT}. Our main interest concerns existence of conormed multiplicative bases in $R$. We show that such bases are necessarily well-founded. By \cite{FT}, such bases always exist when $R \in \mathfrak R _K$ is countable type. We show that they also exist whenever the socle length of $R$ is $2$, but give examples of $K$-algebras of socle length $4$ possessing no conormed multiplicative bases. These examples are quite close to countable type: their dimension sequence is $(\aleph_0,\aleph_0,\mathfrak{b},1)$ where $\aleph_0 < \mathfrak{b} \leq 2^{\aleph_0}$ is the bounding number.    
\end{abstract}

\date{\today}

\thanks{Research supported by GA\v CR 26-22734S, GAUK 101524 and SVV-2020-260721.}
	

\maketitle

\section{Introduction}

Let $K$ be a field, $R$ be a $K$-algebra and $B$ be a $K$-basis of $R$. Then $B$ is \emph{multiplicative} if for all $b, b^\prime \in B$, either $b\cdot b^\prime = 0$ or else $b\cdot b^\prime \in B$, cf.\ \cite{Gr}. Algebras possessing a multiplicative basis are abundant. For example, the standard basis $B$ of any path algebra $R = \langle KQ \rangle$ of a quiver $Q$ is such, so is the basis $B = G$ of the group algebra $R = KG$ of any group $G$, and $B = M$ where $M$ is the set of all monic monomials in the polynomial algebra $R = K[X]$ over any set of commuting variables $X$.   

A major classic result \cite{BGRS} says that each finite-dimensional $K$-algebra over an algebraically closed field $K$ has even a \emph{normed} multiplicative basis, meaning that $B$ contains a complete set of pairwise orthogonal primitive idempotents of $R$ as well as a basis of each power of the Jacobson radical of $R$. 

Dually, conormed multiplicative bases arise naturally in the study of semiartinian $K$-algebras $R$: a basis $B$ is \emph{conormed} if it contains a basis of each term of the socle sequence of $R$, \cite{FT}. In \cite{RTZ}, for the class of all semiartinian von Neumann regular $K$-algebras $R$ with primitive factors artinian, a set of invariants called the dimension sequence of $R$, was defined. The main result of the paper \cite{FT} says that in case $R$ is of countable type (i.e., the socle length of $R$ is countable, and the dimensions of all the consecutive layers of the socle sequence are countable), the dimension sequence characterizes $R$ up to an isomorphism. Moreover, $R$ possesses a conormed multiplicative basis consisting of idempotents.

One of the sources of von Neumann regular algebras with a multiplicative basis are group, and more in general, inverse semigroup, algebras of locally finite groups and semigroups, characterized in the classic work of Conell \cite{C} and the recent paper \cite{SW}, respectively.      

\medskip
In the present paper, we study conormed multiplicative bases $B$ of semiartinian algebras $R$. In Section 3, we relate semiartinianity of $R$ to well-foundedness of the poset $(B,\preccurlyeq )$ where 
$B$ is a multiplicative basis of $R$. In Section 4, we restrict to the setting of a class $\mathfrak R _K$ of semiartinian von Neumann regular $K$-algebras with primitive factors artinian studied in \cite{FT}. We show that all algebras $R \in \mathfrak R _K$ of socle length $2$ have a conormed multiplicative basis consisting of idempotents. Then we construct examples of algebras $R \in \mathfrak R _K$ of socle length $3$ that have the same property, but are not of countable type. Finally, in Section 5, we generalize a construction from \cite{BR} and prove existence of algebras $R \in \mathfrak R _K$ of socle length $4$ that do not possess any conormed multiplicative bases. These algebras are still quite close to countable type in the sense that their dimension sequence is $(\aleph_0,\aleph_0,\mathfrak{b},1)$ where $\mathfrak{b}$ is the bounding number (so $\aleph_0 < \mathfrak{b} \leq 2^{\aleph_0}$). 

\section{Preliminaries}

In what follows, $K$ denotes a field and $R$ an (infinite dimensional) unital $K$-algebra. 

The relations $\preccurlyeq$, $\simeq_R$, and $\prec_R$ concern principal right ideals of $R$: $r^\prime \preccurlyeq r$ if $r^\prime R \subseteq rR$, $r^\prime \prec_R r$ if $r^\prime R \subsetneq rR$, and $r^\prime \simeq_R r$ if $r^\prime R = rR$, respectively. We will omit the subscript $R$ when the context is clear. Let $B$ be a subset of $R$. Then the poset $(B,\preccurlyeq)$ is \emph{well-founded} in case $B$ contains no infinite decreasing $\prec$-chains of elements.  

A strictly increasing continuous chain of two-sided ideals of $R$, $\mathcal I = (I_\beta \mid \beta \leq \rho + 1)$, such that $I_0 = 0$ and $I_{\rho + 1} = R$ is called a \emph{filtration} of $R$. 
The algebra $R$ is right \emph{semiartinian} in case each non-zero right module contains a minimal submodule. In this case, $R$ possesses a filtration $\mathcal S = (I_\beta \mid \beta \leq \rho + 1)$ such that $I_{\alpha + 1}/I_\alpha = \Soc {R/I_\alpha}$ for each $\alpha \leq \rho$. This filtration is the (right) \emph{socle sequence} of $R$, and the ordinal $\sigma + 1$ is called the (right) \emph{socle length} of $R$. These are also known as the (right) \emph{Loewy series} and the (right) \emph{Loewy length} of $R$. 

The algebra $R$ is (von Neumann) \emph{regular} in case for each $r \in R$ there exists an $s \in R$ such that $rsr = r$. Since minimal right (left) ideals of a regular algebra $R$ correspond to primitive idempotents of $R$, the right and left socle sequences of $R$ coincide. A regular algebra has \emph{primitive factors artinian} in case $R/P$ is artinian for each prime ideal $P$ of $R$ (see \cite[Chap. 6]{G}). 

\medskip
A regular algebra $R$ is \emph{Boolean} in case each $r \in R$ is an idempotent. Then $K = \F _2$, $R$ is commutative, and for each $r, r^ \prime \in R$, we have $r^\prime \preccurlyeq r$ iff $r^\prime = r \cdot r^\prime$. Boolean ($\F _2$-) algebras $(R,+,-,0,\cdot,1)$ can equivalently be studied as (classic) Boolean algebras $\mathcal B = (R,\vee,\wedge,0,1)$ where $r \vee r^\prime = r + r^\prime + r\cdot r^\prime$ and $r \wedge r^\prime = r\cdot r^\prime$. In particular, atoms of $\mathcal B$ coincide with the primitive idempotents in $R$, and ideals in $\mathcal B$ are just the ideals of $R$. Hence factor-algebras of $\mathcal B$ correspond to the factor-rings of $R$. Moreover, $\Soc {R}$ is the ideal in $\mathcal B$ generated by the atoms, whence $R$ is semiartinian, iff $\mathcal B$ is superatomic. A Boolean algebra $\mathcal B$ is \emph{well-generated} if $\mathcal B$ contains a sublattice $L$ such that $L$ generates $\mathcal B$ as a Boolean algebra, and $(L, \preccurlyeq )$ is well-founded, \cite{BR}. For a cardinal $\lambda$, we will denote by ${\mathcal P}(\lambda)$ the Boolean algebra of all subsets of $\lambda$.  
                             
\section{Semiartinian algebras}

We start by recalling several notions relating $K$-bases and chains of ideals in $R$. 

\medskip
\begin{definition}\label{defall}
\rm 
Let $B$ be a $K$-basis of $R$. If $\mathcal I = (I_\beta \mid \beta \leq \rho + 1)$ is a filtration of $R$, then $B$ is \emph{$\mathcal I$-conormed} in case for each $\beta \leq \rho$, $B \cap I_\beta$ is a $K$-basis of $I_\beta$. In the particular case when the $K$-algebra $R$ is right semiartinian and $\mathcal I = \mathcal S$ is the right socle sequence of $R$, an $\mathcal S$-conormed $K$-basis of $R$ is called a \emph{conormed basis} of $R$ (cf.\ \cite[\S 6]{FT}). 

\medskip
A $K$-basis $B$ of $R$ is \emph{multiplicative} if for all $b, b^\prime \in B$, either $b\cdot b^\prime = 0$ or else $b\cdot b^\prime \in B$, see, e.g.,\ \cite{Gr} or \cite[\S 5]{FT}. Moreover, $B$ is \emph{strong} in case $b\cdot b^\prime \in B$ for all $b, b^\prime \in B$. For example, if $G$ is any group, then $B = G$ is a strong multiplicative $K$-basis of the group algebra $R = KG$.

Let $B$ be a multiplicative $K$-basis of $R$. Let $E_B$ be the set of all idempotents in $B$. Notice that for all $b, b^\prime \in B$, $b^\prime \preccurlyeq b$ is equivalent to the existence of a $b^{\prime\prime} \in B$ such that $b\cdot b^{\prime\prime} = b^\prime$. In particular, if $e, e^\prime \in E_B$, then $e^\prime \preccurlyeq e$, iff $e\cdot e^\prime = e^\prime$. If $R$ is commutative then $e \simeq_R e^\prime$, iff $e= e^\prime$. 
 
\medskip
Let $R$ be regular $K$-algebra with a multiplicative basis $B$. For each $b \in B$, let $C_b = \{ b^\prime \in B \mid b^\prime \simeq_R b \}$ be the equivalence class of $b$ in the relation $\simeq_R$ on $B$. The regularity of $R$ implies that for each $b \in B$ there exists $b^\prime \in B$ such that $b\cdot b^\prime\cdot b = b$, so $e_b := b\cdot b^\prime \in E_B$ and $e_b \simeq_R b$. By the above, if $R$ is moreover commutative, then $e_b$ is the only idempotent in $C_b$, so $B$ is the disjoint union of the sets $C_e$ ($e \in E_B$).
\end{definition}

\bigskip

Our first goal will be to show that the existence of a conormed multiplicative $K$-basis $B$ in a right semiartinian $K$-algebra $R$ implies that the poset $(B,\preccurlyeq)$ is well-founded. 

We start with a simple observation: 

\begin{lemma}\label{A} Let $R$ be a $K$-algebra and $\mathcal I = (I_\beta \mid \beta \leq \rho + 1)$ be a filtration of $R$. Then there exists an $\mathcal I$-conormed $K$-basis of $R$.

In particular, each right semiartinian $K$-algebra has a conormed $K$-basis.
\end{lemma}

\begin{proof} This is immediate from the fact that for each $\beta \leq \rho$, $I_\beta$ is a $K$-module direct summand in $I_{\beta+1}$. 
\end{proof}  

\begin{lemma}\label{B} Let $R$ be a $K$-algebra and $\mathcal I = (I_\beta \mid \beta \leq \rho + 1)$ be a filtration of $R$ such that $I_{\beta + 1}/I_\beta$ is a completely reducible module for each $\beta \leq \rho$. Assume that $F_0 \supsetneq F_1 \supsetneq \dots $ is a strictly decreasing infinite chain of finitely generated right ideals of $R$. Then there exist an ordinal $\beta \leq \rho$ and a natural number $k < \omega$ such that $I_\beta \subsetneq F_k + I_\beta = F_{k+1} + I_\beta = F_{k+2} + I_\beta = \dots \subseteq I_{\beta +1}$.
\end{lemma}

\begin{proof} For each $i < \omega$, we let $\beta_i \leq \rho + 1$ be the smallest (non-limit) ordinal such that $F_i \subseteq I_{\beta_i}$. Then for each $i < \omega$, we have $\beta_i \geq \beta_{i+1}$, so there exists a $j < \omega$ such that $\beta_j = \beta_{j+1} = \dots$. Since $I_{\beta_j}/I_{\beta_{j}-1}$ is a completely reducible module, there exists a $j \leq k < \omega$ such that the decreasing chain of non-zero finitely generated submodules of $I_{\beta_j}/I_{\beta_{j}-1}$,
$$(F_j + I_{\beta_{j-1}})/I_{\beta_{j-1}} \supseteq (F_{j+1} + I_{\beta_{j-1}})/I_{\beta_{j-1}} \supseteq \dots$$ 
stabilizes from $k$ on. Then $I_{\beta_{j-1}} \subsetneq F_k + I_{\beta_{j-1}} = F_{k+1} + I_{\beta_{j-1}} = \dots \subseteq I_{\beta_j}$. 
\end{proof}

\begin{lemma}\label{C} Let $R$ be a $K$-algebra possessing an $\mathcal I$-conormed multiplicative $K$-basis $B$. Let $\mathcal I = (I_\beta \mid \beta \leq \rho + 1)$ be a filtration of $R$ such that $I_{\beta + 1}/I_\beta$ is a completely reducible module for each $\beta \leq \rho$. Then $(B,\preccurlyeq)$ is \emph{well-founded}. 
\end{lemma}

\begin{proof} Assume that $( b_i \mid i < \omega )$ is a strictly $\preccurlyeq$-decreasing chain in $B$, that is, $b_{0}R \supsetneq b_{1}R \supsetneq \dots $ is a strictly decreasing chain of principal right ideals of $R$. By Lemma \ref{B}, there exist an ordinal $\beta \leq \rho$ and a natural number $k < \omega$ such that 

$$I_\beta \subsetneq b_{k}R + I_\beta = b_{k+1}R + I_\beta = \dots \subseteq I_{\beta +1}.$$

In particular, $b_{k} = b_{k+1}r + s$ for some $r \in R$ and $s \in I_\beta$. Moreover, $r = \sum_{i < m} c_i k_i$ for some $c_i \in B$ such that $b_{k+1}\cdot c_i \neq 0$ and $0 \neq k_i \in K$. Since $B$ is $\mathcal I$-conormed, $s = \sum_{j < n} d_j l_j$ for some $d_j \in B \cap I_\beta$ and $0 \neq l_j \in K$. For each $i < m$, $b_{k} \neq b_{k+1}\cdot c_i$, because $b_{k+1}\cdot c_i \in b_{k+1}R$. Also, for each $j < n$, $b_k \neq d_j$ since $b_{k} \notin I_\beta$. Thus the equality $b_{k} =  \sum_{i < m} b_{k+1} c_i k_i + \sum_{j < n} d_j l_j$ contradicts the $K$-independence of the multiplicative basis $B$. 
\end{proof} 

Our first goal now easily follows:

\begin{corollary}\label{CC} Let $R$ be a right semiartinian $K$-algebra. Let $B$ be any conormed multiplicative $K$-basis of $R$. Then $(B,\preccurlyeq)$ is well-founded.
\end{corollary}

The fact that $(B,\preccurlyeq)$ is well-founded just says that there are no strictly decreasing chains of principal right ideals generated by the elements of $B$. This does not mean that $R$ is left perfect, i.e., that $R$ contains no strictly decreasing chains of principal right ideals at all. In fact, for a regular algebra $R$, perfectness already implies that $R$ is completely reducible.

The adjective {\lq}conormed{\rq} cannot be omitted from Corollary \ref{CC}, even if $B$ is a strong multiplicative $K$-basis of $R$, as shown by the following example: 

\begin{example}\label{counterex1} Let $K$ be a field and $R$ be the $K$-algebra of all eventually constant sequences of elements of $K$. Then $R$ is a countable dimensional commutative regular semiartinian $K$-subalgebra of $K^\omega$. 

Let $C = \{ 1_i \mid i < \omega \}$ be the canonical $K$-basis of $\Soc R = K^{(\omega)}$. Then $B = C \cup \{ 1 \}$ is a conormed multiplicative $K$-basis of $R$, so $(B,\preccurlyeq)$ is well-founded. 

However, if we let $b_i = 1 - (1_0 + \dots + 1_{i})$ ($i < \omega$), then $B^\prime = \{ 1 \} \cup \{ b_i \mid i < \omega \}$ is a strong multiplicative $K$-basis of $R$, but $(B^\prime, \preccurlyeq )$ is not well-founded, as $R \supsetneq b_0R \supsetneq b_1R \supsetneq \dots$ is a strictly decreasing chain of principal right ideals of $R$. 
\end{example}

\medskip
If $R$ is any $K$-algebra with a multiplicative $K$-basis $B$ and $I$ is an ideal of $R$ which is generated by a subset of $B$, then it is easy to see that $\{ b + I \mid b \in B \setminus I \}$ is a multiplicative $K$-basis of the $K$-algebra $R/I$, see, e.g.,\ \cite[Theorem 2.3]{Gr}. Moreover, we have

\begin{lemma}\label{D} Let $R$ be a $K$-algebra with a filtration $\mathcal I = (I_\beta \mid \beta \leq \rho + 1)$. Let $B$ be an $\mathcal I$-conormed multiplicative $K$-basis of $R$ and $\beta \leq \rho$. 

Then the set $B_\beta = \{ b + I_\beta \mid b \in B \setminus I_\beta \}$ is an $\mathcal I _\beta$-conormed multiplicative basis of the $K$-algebra $R/I_\beta$, where $\mathcal I _\beta = ( I_\gamma/I_\beta \mid \beta \leq \gamma \leq \rho + 1 )$. Moreover, $E_{B_\beta} = \{ e + I_\beta \mid e \in E_B \setminus I_\beta \}$. 

The relation $\preccurlyeq _{R/I_{\beta}}$ (in simplified notation $\preccurlyeq_\beta$) on $B_\beta$ is induced by $\preccurlyeq _R$ in the sense that $b^\prime + I_\beta \preccurlyeq _\beta b + I_\beta$, iff $b^\prime \preccurlyeq_R b$, for all $b, b^\prime \in B \setminus I_\beta$. Similarly, the relations $\simeq _{R/I_{\beta}}$ and $\prec _{R/I_{\beta}}$ on $B_\beta$ are induced by $\simeq_R$ and $\prec_R$ on $B$, respectively.
\end{lemma}
\begin{proof} For the first claim, we only have to prove that $B_\beta$ is $K$-independent. Assume that $s = \sum_{i < n} b_i\cdot k_i \in I_\beta$ for some $b_i \in B \setminus I_\beta$ and $k_i \in K$ ($i < n$). Since $B$ is an $\mathcal I$-conormed basis of $R$, necessarily $s = 0$. Since $B$ is $K$-independent, we conclude that $k_i = 0$ for all $i < n$. 

For the second claim, note that if $b \in B \setminus I_\beta$ and $b^2 - b \in I_\beta$, then $b^2 = b \in E_B$ because $B$ is an $\mathcal I$-conormed multiplicative basis of $R$.

Finally, if $b, b^\prime \in B \setminus I_\beta$ and $b^\prime + I_\beta \preccurlyeq _\beta b + I_\beta$, then by the above, $b\cdot b^{\prime\prime} - b^\prime \in I_\beta$ for some $b^{\prime\prime} \in B \setminus I_\beta$. Since $B$ is multiplicative and $\mathcal I$-conormed, $b\cdot b^{\prime\prime} = b^\prime$, whence $b^\prime \preccurlyeq b$. The remaining assertions are clear. 
\end{proof}

\medskip
Next, we turn to the converse question of when $(B,\preccurlyeq )$ being well-founded implies that $R$ is semiartinian. Part (a) of the following example shows that this may fail even if $B$ is a strong multiplicative $K$-basis of a commutative regular $K$-algebra $R$: 

\begin{example}\label{counterex3} Let $G$ be an infinite locally finite group, $K$ be a field whose characteristic does not divide the order of any element of $G$. Let $R = KG$ be the group algebra. Then $R$ is regular, but not completely reducible by the classic theorems of Connell and Maschke. Moreover, $G$ is a strong multiplicative $K$-basis of $R$, and $g \simeq_R g^\prime$ for all $g, g^\prime \in G$. Thus $(G,\preccurlyeq )$ is trivial, hence well-founded, and all $g \in G$ are $\preccurlyeq$-minimal elements of $G$. 

Consider the particular case when $G$ is the Pr\"{u}fer $p$-group for some prime $p \neq \chr K$. 

(a) If $K$ is algebraically closed, then $\Soc R = 0$ by \cite[Satz 2.2]{M} or \cite[p.1]{R}, so for each $g \in G$, $gR = R$ contains no minimal right ideals. 

(b) If $K$ is a finite extension of its prime field, then $\Soc R$ is the fundamental ideal of $R$ (= the ideal of $R$ generated by $1-g$ for all $g \in G$). So $R$ is semiartinian of socle length $2$, cf.\ \cite[Theorem 4.3]{R}. Since $R$ is a regular $K$-algebra of dimension $\aleph_0$ (= $\card G$), there is a set $\{ e_i \mid i < \omega \}$ consisting of pairwise orthogonal primitive (central) idempotents in $R$ such that $\Soc R = \bigoplus_{i < \omega} e_iR$. 

For each $i < \omega$, let $G_i = \{ e_i g \mid g \in G \}$. Then the set $G_i$ $K$-generates $e_iR$, but it is not $K$-independent (because $1 - e_i = \sum_{j < n} g_j k_j$ implies $\sum_{j < n} e_i g_j k_j = 0$). Let $H_i \subsetneq G_i$ be a maximal $K$-independent subset of $G_i$ containing $e_i$. Then $B = \{ 1 \} \cup \bigcup_{i< \omega} H_i$ is a conormed $K$-basis of $R$ with $C_{e_i} = H_i$ for each $i < \omega$. (For a more detailed description of primitive idempotents in group algebras, we refer to the survey \cite{O}.)
\end{example} 

\begin{lemma}\label{regmbase} Let $R$ be a regular $K$-algebra with a multiplicative $K$-basis $B$. Then the following hold true:

\begin{enumerate}
\item For each $b \in B$, $bR = \bigoplus_{b^\prime \preccurlyeq b} b^\prime K$. 
\item Assume $b \in B$ is a $\preccurlyeq$-minimal element of $B$. Then $bR = \bigoplus_{b^\prime \in C_b} b^\prime K$. 

Moreover, if $C_b$ is finite, then $0 \neq bR \subseteq \Soc R$, so $bR$ is a (finite) direct sum of minimal right ideals of $R$.
\item Assume $R$ is commutative. Let $E \subseteq E_B$ be a representative set (up to $\simeq_R$) of all $\preccurlyeq$-minimal elements of $B$. Let $E^\prime$ be the subset of $E$ consisting of those $e \in E$ with $C_e$ finite. Then $E$ is a set of pairwise orthogonal idempotents of $R$, and $(\bigoplus_{e \in E^\prime} eR) \oplus C = \Soc R$ for a right ideal $C$.

Assume moreover that $(B,\preccurlyeq)$ is well-founded. If $0 \neq c \in C$ is a primitive idempotent in $R$, then there exists $e \in E_B$ such that $e$ is the $\preccurlyeq$-smallest element of $B$ satisfying $c \preccurlyeq e$. Moreover, $C_e$ is infinite, and there exist $n > 0$, $0 \neq k_i \in K$, $b_i \in B$, $b_i \simeq_R e$ ($i < n$) such that $c = \sum_{i < n} b_ik_i$.
\end{enumerate}
\end{lemma}       
 \begin{proof} (1) Clearly $b^\prime \in bR$ for each $b^\prime \preccurlyeq b$, $\bigoplus_{b^\prime \preccurlyeq b} b^\prime K \subseteq bR$. 

Since $R$ is regular, in order to prove the opposite inclusion, we can w.l.o.g.\ assume that $b$ is an idempotent. Let $r = \sum_{i < n} b_i k_i \in bR$ with $b_i \in B$ and $0 \neq k_i \in K$ for all $i < n$. Then $r = b\cdot r = \sum_{i < n} b\cdot b_i k_i$. So the left multiplication by $b$ is a permutation, $\pi$, of the finite set $F = \{ b_i \mid i < n \}$. Let $m$ be the order of $\pi$. Then the multiplication by $b^m$  is identity on $F$. Since $b$ is an idempotent, $\pi = id_F$, whence $b\cdot b_i = b_i$ and $b_i \preccurlyeq b$ for all $i < n$. 

(2) If $b \in B$ is a $\preccurlyeq$-minimal element of $B$, then $b^\prime \in C_b$ for all $b^\prime \preccurlyeq b$, and part (1) applies. If moreover $C_b$ is finite, then all right ideals contained in $bR$ are finite-dimensional, whence $bR$ is a finite direct sum of indecomposable right ideals. Since $R$ is regular, the indecomposable right ideals are simple, whence $bR \subseteq \Soc R$. 

(3) If $e$ and $f$ are distinct elements of $E$ and $ef \neq 0$, then $ef \in E_B$, $ef \preccurlyeq e$, and $ef = fe \preccurlyeq f$, in contradiction with the minimality of $e$ and $f$. Thus $E$ is a set of pairwise orthogonal idempotents of $R$. That $(\bigoplus_{e \in E^\prime} eR) \oplus C = \Soc R$ for a right ideal $C$ follows by part (2).

Assume $(B,\preccurlyeq)$ is well-founded and let $c \in C$ be a primitive idempotent. Then $c = \sum_{j < n} b_j k_j$ and $b_j = e_jb_j$ for some $n > 0$, $0 \neq k_j \in K$, $e_j \in E_B$, $b_j \in B$, $b_j \simeq_R e_j$. Since $c^2 = c$, $c\cdot e_k \neq 0$ for some $k < n$. As $c$ is primitive, $c\cdot e_k = c$, that is, $c \preccurlyeq e_k$. The well-foundedness of $(B,\preccurlyeq)$ yields a $\preccurlyeq$-minimal element $e \in E_B$ such that $c \preccurlyeq e$. Such $e$ is unique, since for each $\preccurlyeq$-minimal element $e \neq e^\prime \in E_B$ with $c \preccurlyeq e^\prime$, $c = c\cdot e = c\cdot e^\prime\cdot e$, so $e^\prime\cdot e \in E_b$ and both $e^\prime\cdot e \prec_R e$ and $e^\prime\cdot e \prec_R e^\prime$, a contradiction. Also, $C_e$ is infinite, as $c \in C \cap eR \neq 0$. 

Finally, $c = e\cdot r$ where $r = \sum_{i < m} e\cdot b^\prime_i\cdot k_i$, $e\cdot b^\prime_i \in B$, and $e\cdot b^\prime_i \preccurlyeq e$, so $e\cdot b^\prime_i \simeq_R e$ by the minimality of $e$.
\end{proof}

We note that even if $B$ is a conormed multiplicative $K$-basis of a commutative regular semiartinian $K$-algebra $R$, $(B,\preccurlyeq)$ is well-founded, and $C_b$ is finite for each $\preccurlyeq$-minimal element $b \in B$, none of the right ideals $bR$ generated by the $\preccurlyeq$-minimal elements $b \in B$ has to be minimal:

\begin{example}\label{counterex2} Let $K$ be a field with $\chr K \neq 2$ and $R$ be the commutative semiartinian regular $K$-algebra from Example \ref{counterex1}.   

For each $i < \omega$, let $c_i = 1_i + 1_{i+1}$ and $d_i = 1_i - 1_{i+1}$. Let $C = \{ c_{2i} \mid i < \omega \}$ and $D = \{ d_{2i} \mid i  < \omega \}$. Then $B = \{ 1 \} \cup C \cup D$ is a conormed multiplicative $K$-basis of $R$, $C \cup D$ is the set of all $\preccurlyeq$-minimal elements of $B$, and $\{ 1 \} \cup C$ is the set of all idempotents in $B$. Though $(B,\preccurlyeq)$ is well-founded by Corollary \ref{CC}, $bR$ is not a minimal ideal of $R$ for any $b \in B$. 
\end{example}

Now, we can prove a converse of Corollary \ref{CC} in the setting of commutative regular $K$-algebras. Notice that the assumption of $C_b$ being finite for each $b \in B$ is satisfied when $B$ consists of idempotents, hence in particular when $R$ is a Boolean ($\F _2$-) algebra.

\begin{theorem}\label{comregart} Let $R$ be a commutative regular $K$-algebra with a multiplicative $K$-basis $B$ such that $(B,\preccurlyeq)$ is well-founded. Moreover, assume that $C_b$ is finite for each $b \in B$. Then $R$ is semiartinian, and $B$ is a conormed basis of $R$. 
\end{theorem}
\begin{proof} We will compute the terms of the socle sequence $I_\alpha$ of $R$ together with their $K$-bases $B_\alpha \subseteq B$ by induction on $\alpha$. By Lemma \ref{regmbase}(3), $E = E^\prime$, so $I_1 = \Soc R = \bigoplus_{e \in E} eR$. Moreover, $B_1 = \bigcup_{e \in E} C_e$ is a $K$-basis of $\Soc R$ by Lemma \ref{regmbase}(2). 

Assume that $\alpha > 0$, a $K$-basis $B_\alpha \subseteq B$ of $I_\alpha = \mbox{Soc}_{\alpha} (R)$ has already been constructed, and $I_\alpha \neq R$. Let $\bar R = R/I_\alpha$. For each $r \in R$, let $\bar{r} = r + I_\alpha$. Then $\bar R$ is a commutative regular $K$-algebra. If $\sum_{i < n} \bar{b}_ik_i = 0$ for some $b_i \in B \setminus B_\alpha$ and $0 \neq k_i \in K$, then $\sum_{i < n} b_ik_i \in I_\alpha$. Since $B_\alpha$ is a $K$-basis of $I_\alpha$ and $B$ is a $K$-basis of $R$, necessarily $\sum_{i < n} b_ik_i = 0$, a contradiction. So $\bar B = \{ \bar{b} \mid b \in B \setminus B_\alpha \}$ is a multiplicative $K$-basis of $\bar{R}$. 

We claim that for all $b, b^\prime \in B \setminus B_\alpha$, $\bar{b^\prime} \preccurlyeq_{\bar R} \bar{b}$, iff $b^\prime \preccurlyeq _R b$. The if-part is clear. Conversely, assume there exists $r = \sum_{i < n}b_ik_i \in R$ such that $\bar{b^\prime} = \bar{b}\cdot \bar{r}$. Then $\sum_{i < n}b\cdot b_i\cdot k_i - b^\prime \in I_\alpha$. Since $b^\prime \notin I_\alpha$, we can w.l.o.g.\ assume that  $b\cdot b_i \notin I_\alpha$ for each $i < n$. Then $\sum_{i < n}b\cdot b_i\cdot k_i = b^\prime$, whence  $b\cdot b_i = b^\prime$  for some $i <n$, proving that $b^\prime \preccurlyeq b$. 

In particular, since $(B,\preccurlyeq _R)$ is well-founded, so is $(\bar B,\preccurlyeq_{\bar R})$, and $C_{\bar{b}}$ is finite for each $b \in B \setminus B_\alpha$. 

Let $E_\alpha$ be the set of all $e \in E_B \setminus B_\alpha$ such that $\bar{e}$ is a $\preccurlyeq_{\bar R}$-minimal element of $\bar{B}$. Applying Lemma \ref{regmbase}(3), we get that $\Soc {\bar R} = \bigoplus_{e \in E_\alpha} \bar{e}\bar{R}$. Let $I_{\alpha + 1}$ be the ideal of $R$ such that $I_{\alpha + 1}/I_\alpha = \Soc {\bar R}$. Then $I_{\alpha + 1} = \mbox{Soc}_{\alpha + 1}(R)$. Let $B^\prime_\alpha = \{ b \in B \setminus B_\alpha \mid b \simeq_R e \hbox{ for some } e \in E_\alpha \}$. Then $B_{\alpha +1} = B_\alpha \cup B^\prime_\alpha$ is a $K$-basis of $\mbox{Soc}_{\alpha + 1}(R)$.  

If $\alpha$ is a limit ordinal, then $\mbox{Soc}_{\alpha}(R) = \bigcup_{\beta < \alpha} \mbox{Soc}_{\beta} R$, and we let $B_\alpha = \bigcup_{\beta < \alpha} B_\beta$. Clearly, $B_\alpha$ is a $K$-basis of $\mbox{Soc}_{\alpha}(R)$.            
\end{proof}

\begin{remark}\label{rem1}
Without the assumption of finiteness of $C_b$ for all $b \in B$, Theorem \ref{comregart} may fail in the sense that $R$ need not be semiartinian or $B$ need not be conormed: just consider the case of $R = KG$ and $B = G$ in the setting of parts (a) and (b) of Example \ref{counterex3}, respectively. 
\end{remark}

For commutative regular $K$-algebras $R$, Corollary \ref{CC} and Theorem \ref{comregart} combine into the following criterion of well-foundedness of $(B,\preccurlyeq)$ for a multiplicative $K$-basis $B$ of $R$:

\begin{corollary}\label{C+} Let $R$ be a commutative regular $K$-algebra with a multiplicative $K$-basis $B$ such that $C_b$ is finite for each $b \in B$ (e.g., assume that $R$ is a Boolean $\F _2$-algebra). Then $R$ is semiartinian and $B$ is conormed, if and only if $(B,\preccurlyeq)$ is well-founded.
\end{corollary}

\section{Algebras in the class $\mathfrak R _K$}

In this section, we will investigate a particular class of commutative semiartinian regular $K$-algebras introduced in \cite{FT}. First, we recall the definition and basic properties of these algebras: 

Let $R$ denote a commutative semiartinian regular $K$-algebra with the socle sequence $\mathcal S = (S_\alpha \mid \alpha \leq \sigma + 1)$. Let $\lambda_\alpha$ be the $K$-dimension of its $\alpha$th layer $S_{\alpha + 1}/S_\alpha$. So the top layer dimension, $\lambda_\sigma$, is finite, while $\lambda_\alpha$ is infinite for all $\alpha < \sigma$. 

Then $R \in \mathfrak R _K$, if for each $\alpha \leq \sigma$, $S_{\alpha + 1}/S_\alpha$ is isomorphic -- as a $K$-algebra without unit -- to $K^{(\lambda_\alpha)}$. In this case $S_{\alpha + 1}/S_\alpha = \Soc {R/S_\alpha} = \bigoplus_{\beta < \lambda_\alpha} P_{\alpha \beta}$ where $\{ P_{\alpha \beta} \mid \beta < \lambda_\alpha \}$ is a representative set all simple projective $R/S_\alpha$-modules. Moreover, $\Dim {K}{P_{\alpha \beta}} = 1$ and $\End {R}{P_{\alpha \beta}} = \End {R/S_\alpha}{P_{\alpha \beta}} \cong K$ for all $\alpha \leq \sigma$ and $\beta < \lambda_\alpha$. We will call the sequence of cardinals $(\lambda_\alpha \mid \alpha \leq \sigma )$ a (simplified) \emph{dimension sequence} of $R$. (In the notation of \cite{FT} and \cite{RTZ}, the (full) dimension sequence of $R$ would read $\{ (\lambda_\alpha, \{ (1,K) \mid \beta < \lambda_\alpha \}) \mid \alpha \leq \sigma \}$.)     

Notice that if $R \in \mathfrak R _K$, then $R/I \in \mathfrak R _K$ for each proper ideal $I$ of $R$.   

By \cite[Lemma 3.9]{FT}, if $R \in \mathfrak R _K$, then $R$ is a finite $K$-algebra direct sum  $R = R_0 \boxplus \dots \boxplus R_{\lambda_\sigma - 1}$, where for each $i < \lambda_\sigma$, $R_i \in \mathfrak R _K$ has socle length $\sigma$ and the top layer dimension of $R_i$ is $1$. So when developing a structure theory of the algebras in the class $\mathfrak R _K$, we can w.l.o.g.\ assume that $\lambda_\sigma = 1$, and that $1_R \in B$ whenever $B$ is a conormed (and multiplicative) $K$-basis of $R$. 

Also, if $R \in \mathfrak R _K$, then w.l.o.g., $S_1 = K^{(\lambda_0)}$, and $R$ is a $K$-subalgebra of $K^{\lambda_0}$, cf.\ \cite[Lemma 3.5]{FT}. 

For each $r \in K^{\lambda_0}$, we let $s(r) \subseteq \lambda_0$ denote the support of $r$. Also, for each $A \subseteq \lambda_0$, let $1_A \in K^{\lambda_0}$ be the characteristic function of $A$. 

\begin{example}\label{boolex} Let $K = \F _2$ and $\mathcal B = (R,\vee,\wedge,0,1)$ be a superatomic Boolean algebra. Then $R$ is a commutative semiartinian regular $\mathbb{Z}_2$-algebra and $R \in \mathfrak R _{\F_2}$.
\end{example} 

For $K$-algebras in the class $\mathfrak R _K$, Lemma \ref{A} can be strengthened as follows:

\begin{lemma}\label{E} Let $K$ be a field and $R \in \mathfrak R _K$. Then $R$ possesses a conormed $K$-basis consisting of idempotents.
\end{lemma}
\begin{proof} Let $\mathcal S = (S_\alpha \mid \alpha \leq \sigma + 1)$ be the socle sequence of $R$. As mentioned above, we can w.l.o.g.\ assume that $\lambda_\alpha = 1$, and $S_1 = K^{(\lambda_0)} \subsetneq \dots \subsetneq S_{\sigma + 1} = R \subsetneq K^{\lambda_0}$. 

By induction on $0 < \alpha \leq \sigma$, we will construct a continuous chain of multiplicative $K$-bases $B_\beta$ of $I_\beta$ consisting of idempotents as follows: First, we let $B_1 = \{ 1_{\{\alpha \}} \mid \alpha < \lambda_0 \}$. This is clearly a $K$-basis of the socle $S_1$ of $R$. 

Assume that multiplicative $K$-bases $B_\beta$ of $S_\beta$ consisting of idempotents have already been constructed for all $0 < \beta \leq \alpha < \sigma$ so that $B_\beta \cap S_\gamma = B_\gamma$ for all $0 < \gamma < \beta \leq \alpha$. Since $S_{\alpha + 1}/S_{\alpha} \cong K^{(\lambda_\alpha)}$ is the socle of the regular $K$-algebra $\bar{R} = R/S_{\alpha} \in \mathfrak R _K$, $S_{\alpha + 1}/S_{\alpha} = \bigoplus_{\gamma < \lambda_\alpha} \bar{e_\gamma} \bar{R}$ for a set $\{ \bar{e_\gamma} \mid \gamma < \lambda_\alpha \}$ of primitive idempotents of $\bar{R}$ such that the (simple projective) $\bar R$-modules $\bar{e_\gamma} \bar{R}$ have $K$-dimension $1$. 

By \cite[Proposition 2.18]{G}, for each $\gamma < \lambda_\alpha$, there exists an idempotent  $e_\gamma \in R$ such that $\bar{e_\gamma} = e_\gamma + S_\alpha$. Then $e_\gamma R + S_\alpha = e_\gamma K \oplus S_\alpha$ for each $\gamma < \lambda_\alpha$, and $S_{\alpha + 1} = \bigoplus_{\gamma < \lambda_\alpha} e_\gamma K \oplus S_{\alpha}$ (as $K$-modules).

It follows that $B_{\alpha + 1} = B_\alpha \cup \{ e_\gamma \mid \gamma < \lambda_\alpha \}$ is a $K$-basis of $S_{\alpha + 1}$, and $B_{\alpha + 1} \cap S_\beta = B_\alpha \cap S_\beta = B_\beta$ for each $0 < \beta \leq \alpha$.  

If $\alpha$ is a limit ordinal $\leq \sigma$, we let $B_\alpha = \bigcup_{0 < \beta < \alpha} B_\beta$. Then $B_\beta \cap S_\gamma = B_\gamma$ for all $0 < \gamma < \beta \leq \alpha$.

Finally, let $B = B_\sigma \cup \{ 1_{K^{\lambda_\alpha}} \}$. Then $B$ is a conormed $K$-basis of $R$ consisting of idempotents.  
\end{proof}

By \cite[Corollary 7.4]{FT}, $R$ has a conormed multiplicative basis $B$ whenever $R \in  \mathfrak R _K$ is of \emph{countable type}, i.e., when $\sigma$ is countable, and $\lambda_\alpha$ is countable for each $\alpha \leq \sigma$. In fact, $B$ can moreover be chosen to consist of idempotents, cf.\ \cite[Lemma 6.3]{FT}. 

The same is true for any $R \in \mathfrak R _K$ of socle length $2$, even if $\lambda_0$ is uncountable:  

\begin{lemma}\label{F} Let $K$ be a field and $R \in \mathfrak R _K$ be of socle length $2$. Then $R$ possesses a conormed multiplicative basis consisting of idempotents.
\end{lemma}
\begin{proof} Let $\bar{E} = ( \bar{e_n} \mid n < \lambda_1 )$ be a complete set of primitive pairwise orthogonal idempotents of the completely reducible $K$-algebra $R/S_1 \cong K^{\lambda_1}$. Since $R$ is regular, $\bar{E}$ can be lifted to a complete set $E = ( e_n \mid n < \lambda_1 )$ of pairwise orthogonal idempotents of $R$ by \cite[Proposition 2.18]{G}. Then $B = E \cup \{ 1_{\{\alpha \}} \mid \alpha < \lambda_0 \}$ is a conormed multiplicative basis of $R$ consisting of idempotents.  
\end{proof}

The question of existence of conormed multiplicative bases for $K$-algebras $R \in \mathfrak R _K$ of socle length $\geq 3$ which are not of countable type is more subtle. In order to address it, we will make further use of the fact that these algebras are $K$-subalgebras of infinite products of the field $K$:

\begin{lemma}\label{G} Let $K$ be a field, $R \in \mathfrak R _K$, and $B$ be a conormed multiplicative $K$-basis of $R$.
\begin{enumerate}
\item If $e \in E_B$, then $e = 1_{s(e)} \in K^{\lambda_0}$. Moreover, for all $b, b^\prime \in B$, we have $b^\prime \preccurlyeq b$, iff $s(b^\prime) \subseteq s(b)$. Let $\mathcal S _B = \{ s(b) \mid b \in B \} \subseteq {\mathcal P}(\lambda_0)$. Then the poset $(\mathcal S _B,\subseteq)$ is well-founded. 
\item For each $e \in E_B$, $C_e = \{ b \in B \mid s(b) = s(e) \}$ is a (commutative) group with respect to the multiplication in $R$, and $e$ is the unit of $C_e$. Moreover, for each $e^\prime \in E_B$ such that $e^\prime \preccurlyeq e$, there is a group homomorphism $\varphi_{e,e^\prime} : C_e \to C_{e^\prime}$ given by $\varphi(b) = b\cdot e^\prime$, and  
$B$ is the disjoint union of the groups $C_e$ ($e \in E_B$). 
\end{enumerate}
\end{lemma}
\begin{proof} (1) The first claim is clear since each $e \in E_B$ is an idempotent in $K^{\lambda_0}$. The characterization of the $\preccurlyeq$ relation holds because $bR = e_bR$ and $s(b) = s(e_b)$ for each $b \in B$, and $s(e^\prime) \subseteq s(e)$ iff $e^\prime \preccurlyeq e$ for all $e, e^\prime \in E_B$. Since $\{ 1_{s(b)} \mid b \in B \} = E_B \subseteq B$, Corollary \ref{CC} yields the well-foundedness of $(\mathcal S _B, \subseteq)$.
 
(2) By part (1), $b \in C_e$ iff $s(b) = s(e)$ iff $e_b = e$. Clearly, $e$ is a unit in $C_e$. Since $B$ is a multiplicative basis of $R$, for each $b \in C_e$ there is a (unique) $c \in C_e$ such that $b\cdot c = e$, so $(C_e,\cdot ,e)$ is a commutative group. As $e^\prime$ is an idempotent, $\varphi_{e,e^\prime}$ is a group homomorphism. 

Since $C_e \cap C_f = \emptyset$ for $e \neq f \in E_B$, and for each $b \in B$, there is a unique $e_b \in E_B$ such that $b \simeq e_b$, the groups $C_e$ ($e \in E_B$) form a partition of the set $B$.
\end{proof}

\medskip
We pause to derive some consequences for the particular case when $R \in \mathfrak R _{\F_2}$ is a superatomic Boolean algebra and $B$ is a conormed multiplicative $\F _2$-basis of $R$. Recall that in this case $B = E_B$, and w.l.o.g., $\lambda_\sigma = 1$, $1_R \in B$, and $\F_2^{(\lambda_0)} \subseteq R = \bigoplus_{b \in B} b \F_2 \subseteq \F_2 ^{\lambda_0}$. 

\begin{lemma}\label{BG} Let $R$ be a semiartinian Boolean $\F _2$-algebra possessing a conormed multiplicative basis $B$ such that $\lambda_\sigma = 1$ and $1_R \in B$. Let $\mathcal S _B = \{ s(b) \mid b \in B \} \subset \lambda_0$. 
\begin{enumerate} 
\item Let $\mathcal L _B$ be the sublattice of ${\mathcal P}(\lambda_0)$ generated by $\mathcal S _B$, and $L_B = \{ 1_A \mid A \in \mathcal L _B \}$. Then $L_B \subseteq R$, and $(L_B,\preccurlyeq _R)$ is well-founded.
\item The Boolean subalgebra $\mathcal B _B$ of ${\mathcal P}(\lambda_0)$ generated by $\mathcal L _B$ contains $\{ s(r) \mid r \in R \}$. Hence $R$ is the Boolean subalgebra of $\mathcal P (\lambda_0)$ generated by $\mathcal L _B$.
\end{enumerate}
\end{lemma}
\begin{proof}
(1) Since $B = E_B$, $B = \{ 1_A \mid A \in \mathcal S _B \}$. Also $1_R \in B$ implies $\lambda_0 \in \mathcal S _B$. As $B$ is multiplicative, $\mathcal S _B \cup \{ \emptyset \}$ is closed under finite intersections. Notice that $\mathcal L _B$ is the set of all finite unions of elements of $\mathcal S_B \cup \{ \emptyset \}$. Indeed, $\mathcal L _B$ clearly contains this set, and this set forms a sublattice of ${\mathcal P}(\lambda_0)$ because $B$ is multiplicative. 

Clearly, $x = 1_{s(x)}$ for each $x \in \F_2^{\lambda_0}$. Assume that $x \in R$ whenever $x \in \F_2^{\lambda_0}$ is such that $s(x)$ is a union of $\leq n$ elements of $\mathcal S _B$. For each such $x \in R$ and each $b \in B$, we have $1_{s(x) \cup s(b)} = 1_{s(y)} + 1_{s(z)} = y + z$ where $y = x + b \in R$ and $z = x \cdot b \in R$. By induction on $n$, it follows that $L_B \subseteq R$.   

Let $l_0 = \bigcup_{i < m} s(b_i) \supsetneq l_1 \supsetneq l_2 \dots$ be a strictly decreasing chain consisting of sets from $\mathcal L _B$. Then there exists $i < n$ such that $l_j \cap s(b_i)$ ($j < \omega$) contains a strictly decreasing subchain starting with $s(b_i)$. Since $l_j \cap s(b_i) \in \mathcal L _B$ for all $0 < j < \omega$, we can proceed and obtain eventually a strictly decreasing chain consisting of sets from $\mathcal S _B$. This contradicts Corollary \ref{CC} which says that $( B,\preccurlyeq )$ is well-founded.

(2) Since $L_B \subseteq R$ by part (1), it suffices to prove the first claim. Recall that $R = \bigoplus_{b \in B} b \F_2$. Assume that $s(r) \in \mathcal B _B$ whenever $r \in R$ is a sum of $n \leq m$ distinct elements $b_i \in B$. For each such $r \in R$ and each $b \in B$ such that $b \neq b_i$ for all $i < n$, we get that $s(r + b) = (s(r) \cup s(b)) \cap (\lambda_0 \setminus s(r \cdot b))$. As $B$ is multiplicative, $r \cdot b$ is a sum of $\leq n$ distinct elements of $B$.  By our assumption, $\lambda_0 \setminus s(r \cdot b) \in \mathcal B _B$, and also $s(r) \cup s(b) \in \mathcal B _B$. So $s(r + b) \in \mathcal B _B$, and the claim follows by induction on $m$.         
\end{proof}

\begin{corollary}\label{CB} Let $R$ be a superatomic Boolean algebra possessing a conormed multiplicative basis $B$. Then $R$ is well-generated.
\end{corollary}
\begin{proof} W.l.o.g., we can assume that $\lambda_\sigma = 1$ and $1_R \in B$. By Lemma \ref{BG}, $R$ is generated by the lattice $\mathcal L _B$ which is well-founded. So $R$ is well-generated. 
\end{proof}
 
\medskip
Next, we will show that the existence of a multiplicative conormed basis of $R$ makes it possible to refine the socle sequence of $R$ using the well-foundedness of the relation $\preccurlyeq$:

\begin{construction}\label{H} Let $K$ be a field, $R \in \mathfrak R _K$ with the socle sequence $\mathcal S = (S_\alpha \mid \alpha \leq \sigma + 1)$. Assume that $R$ has a conormed multiplicative $K$-basis $B$ with $1_R \in B$. 
By induction on $\alpha \leq \sigma$, we define for each $\alpha \leq \sigma$ a strictly increasing (finite or countably infinite) chain of ideals $( I_{\alpha,n} \mid n \leq \rho_\alpha)$ of $R$ such that $I_{\alpha,\rho_\alpha} = S_{\alpha}$ as follows: First, $I_{0,0} = S_0 = 0$ and $\rho_0 = 1$. 

If $\alpha$ is a non-limit ordinal $> 0$, we let $B_{\alpha,0}$ be the set of all $\preccurlyeq$-minimal elements of $(B \cap S_{\alpha}) \setminus S_{\alpha -1}$, and $I_{\alpha,0}$ be the ideal of $R$ generated by $(B \cap S_{\alpha -1}) \cup B_{\alpha,0}$. For each $b \in B_{\alpha,0}$, $(bR + S_{\alpha -1})/S_{\alpha - 1}$ is a simple projective $R/S_{\alpha -1}$-submodule of $S_\alpha/S_{\alpha - 1} \cong K^{(\lambda_{\alpha - 1})}$ of $K$-dimension $1$, whose endomorphism ring is $K$. So $(b + S_{\alpha -1})R = bK \oplus S_{\alpha -1}$ as $K$-modules, and $I_{\alpha,0} = (\bigoplus_{b \in B_{\alpha,0}} bK) \oplus S_{\alpha - 1} \subseteq S_{\alpha}$ as $K$-modules. 

If $B_{\alpha,n}$ and $I_{\alpha,n}$ are already defined for some $n < \omega$, and $I_{\alpha,n} \neq S_{\alpha}$, we let $B_{\alpha,n+1}$ be the set of all $\preccurlyeq$-minimal elements of $(B \cap S_{\alpha}) \setminus I_{\alpha,n}$ and let $I_{\alpha,n+1}$ be the ideal (= $K$-subspace, see Lemma \ref{regmbase}(ii)) of $R$ generated by $I_{\alpha,n} \cup B_{\alpha,n+1}$. 

Since $S_{\alpha}/S_{\alpha -1}$ is completely reducible, either there is an $n < \omega$ such that $I_{\alpha,n} = S_{\alpha}$ and we put $\rho_\alpha = n$, or else $S_{\alpha}$ contains the union $I$ of the strictly increasing chain of ideals $( I_{\alpha,n} \mid n < \omega )$ and we put $\rho_\alpha = \omega$. We will prove that in the latter case $I = S_{\alpha}$, and we will put $I_{\alpha,\omega} = I$. 

If not, then there is a $\preccurlyeq$-minimal element $b_\omega$ of $(B \cap S_{\alpha}) \setminus I \neq \emptyset$. Since $(B,\preccurlyeq)$ is well-founded, there exist $( b_n \mid n < \omega )$ such that $b_n \in B_{\alpha,n}$ for each $n < \omega$ and $b_0 \prec b_1 \prec \dots b_n \prec b_{n+1} \prec \dots \prec b_\omega$. By Lemma \ref{D} $(b_n R + S_{\alpha -1})/S_{\alpha -1} ( n < \omega )$ is a strictly increasing chain of submodules of the completely reducible module $S_{\alpha}/S_{\alpha -1}$. So $(\bigcup_{n < \omega} b_n R + S_{\alpha -1})/S_{\alpha -1} $ is an infinitely generated direct summand in $S_{\alpha}/S_{\alpha -1}$, and hence in $(b_\omega R + S_{\alpha -1})/S_{\alpha - 1}$. This contradicts the fact that the latter module is finitely generated.      

If $\alpha \leq \sigma$ is a limit ordinal, we let $I_{\alpha,0} = S_\alpha$ and $\rho_\alpha = 1$. 
\end{construction}

\begin{remark}\label{RI} Notice that $\mathcal I = ( I_{\alpha,n} \mid \alpha \leq \sigma, n < \rho_\alpha)$ is a filtration of $R$ that refines the socle sequence of $R$, with the first term $I_{0,0} = 0$ and the last term $I_{\sigma,0} = R$, and such that all consecutive factors of the filtration are completely reducible. 
\end{remark}

\begin{definition}\label{Df} 
Let $S$ be an infinite set, and $\mathcal A$ an infinite set of subsets of $S$.
\begin{enumerate} 
\item $\mathcal A$ is an \emph{almost disjoint system} on $S$ in case each $A \in \mathcal A$ is an infinite subset of $S$, but $A \cap A^\prime$ is finite for all $A \neq A^\prime \in \mathcal A$.
\item Let $K$ be a field and $\mathcal A$ be an almost disjoint system on $S$. Then $\mathcal A$ is \emph{$K$-independent}, if the set $\{ 1_{A \cap A^\prime} \mid A \neq A^\prime \in \mathcal A \, \& \, A \cap A^\prime \neq \emptyset \}$ is a $K$-independent subset of $K^{(S)}$.  
\end{enumerate}
\end{definition}

Part $(1)$ in the Definition above defines the notion of an almost disjoint family in the classical sense if the set $S$ is of cardinality $\aleph_0$.

\begin{lemma}\label{I} Let $K$ be a field.
\begin{enumerate}
\item Let $R \in \mathfrak R _K$ be of length $\geq 3$. Assume that $R$ has a conormed multiplicative $K$-basis $B = E_B$ with $1_R \in B$. Then in the notation of Construction \ref{H}, we have the following properties:

If $b \in B_{1,0}$ (i.e., if $b$ is a $\preccurlyeq$-minimal element of $B$), then $\card s(b) = 1$.

Let $\mathcal A = \{ s(b) \mid b \in B_{2,0} \}$. Then $\mathcal A$ is a $K$-independent almost disjoint system on $\lambda_0$. 
\item Let $S$ be an infinite set and $\mathcal A$ be a $K$-independent almost disjoint system on $S$. Then there exists a $K$-algebra $R \in \mathfrak R _K$ of socle length $3$ with a conormed multiplicative $K$-basis $B$ consisting of idempotents, such that $\lambda_0 = \card {S}$, $\lambda_1 = \card {\mathcal A}$, $\lambda_2 = 1$, $S_1 = K^{(S)}$, and $S_2 = S_1 \oplus \bigoplus_{A \in A} 1_A K$. 
\end{enumerate}
\end{lemma}
\begin{proof} (1) Let $e$ be a $\preccurlyeq$-minimal element of $B = E_B$. Take $n \in s(e) \subseteq \lambda_0$. Then 
$$1_{\{n \}} = \sum_{b \in B \cap S_1} b k_{b} = \sum_{b \in B \cap S_1} (e \cdot b) k_{b} = \sum_{b \in B \cap S_1, e\cdot b \neq 0} (e\cdot b) k_{b} = e k$$ 
where $k = \sum_{b \in B \cap S_1, e\cdot b \neq 0} k_{b} \in K$, because by the minimality of $e$, $e\cdot b \neq 0$ implies $e\cdot b \in C_e = \{ e \}$. Thus $k = 1$, $e = 1_{\{ n \}}$, so $s(e) = \{ n \}$.

For the second claim, note that $S_1 = K^{(\lambda_0)} \subseteq R \subseteq K^{\lambda_0}$, so all elements of $B_{2,0}$ have an infinite support. If $b \neq b^\prime \in B_{2,0}$, then $b\cdot b^\prime \in bR \cap b^\prime R \subseteq S_1 = K^{(\lambda_0)}$, whence $1_{s(b\cdot b^\prime)} = b\cdot b^\prime \in B \cap S_1$ in case $b\cdot b^\prime \neq 0$.  

(2) Let $B_1 =  \{ 1_{\{s \}} \mid s \in S \}$ and $B_2 = \{ 1_A \mid A \in \mathcal A \}$. Since $\mathcal A$ is a $K$-independent almost disjoint system on $S$, $D = \{ 1_{A \cap A^\prime} \mid A \neq A^\prime \in \mathcal A \, \& \, A \cap A^\prime \neq \emptyset \}$ is a $K$-independent subset of $K^{(S)}$. Hence there is a subset $C \subseteq B_1$ such that $B^\prime = C \cup D$ is a $K$-basis of $K^{(S)}$. Then $B = B^\prime \cup B_2 \cup \{ 1_{K^S} \}$ is a conormed multiplicative $K$-basis of a $K$-algebra $R \in \mathfrak R _K$ of socle length $3$ such that $K^{(S)} \subseteq R \subseteq K^S$, $S_1 = K^{(S)}$, $S_2 = S_1 \oplus \bigoplus_{A \in A} 1_A K$, $\lambda_0 = \card {S}$, $\lambda_1 = \card {\mathcal A}$, and $\lambda_2 = 1$.   
\end{proof}

Let $\kappa$ be an infinite cardinal and $\lambda$ be any cardinal such that $\kappa \leq \lambda \leq \kappa^\omega$. Then Lemma \ref{I}(2)  yields the following example of a $K$-algebra $R \in \mathfrak R _K$ of socle length $3$ possessing a conormed multiplicative basis $B$ consisting of idempotents, such that $\lambda_0 = \kappa$, $\lambda_1 = \lambda$, and $\lambda_2 = 1$. The example generalizes \cite[Example 7.5]{FT}:

\begin{example}\label{J} Let $\kappa$ be an infinite cardinal and $T$ be the tree consisting of all finite sequences of ordinals $< \kappa$ with the partial order given by the relation of being an initial segment. For each $\mathbf{n} \in T$, let $1_{\mathbf{n}}$ denote the element of $K^{T}$ which is $1$ at each $\mathbf{n^\prime} \in T$ that is an initial segment of $\mathbf{n}$ and $0$ elsewhere. Let $\{ T_\alpha \mid \alpha < \kappa^\omega \}$ be the set of all branches of $T$. 

For each $\alpha < \kappa^\omega$, let $A_\alpha = F(T_\alpha)$ denote the (countably infinite) set of all (finite) initial segments of $T_\alpha$. Then $\mathcal A$ is $K$-independent almost disjoint system on $T$. Moreover, $\{ 1_{A \cap A^\prime} \mid A \neq A^\prime \in \mathcal A \, \& \, A \cap A^\prime \neq \emptyset \} = \{ 1_{\mathbf{n}} \mid \mathbf{n} \in T \}$ is a $K$-basis of $K^{(T)}$.

Let $I$ be any subset of $\kappa^\omega$ such that $T = \bigcup_{\alpha \in I} A_\alpha$. Then $\kappa \leq \card {I} \leq \kappa^{\omega}$. Conversely, for each cardinal $\kappa \leq \lambda \leq \kappa^{\omega}$, there exists a set $I \subseteq \kappa^\omega$ of cardinality $\lambda$ with $T = \bigcup_{\alpha \in I} A_\alpha$.

Let $R_I \in \mathfrak R _K$ denote the $K$-subalgebra of $K^T$ constructed in (the proof of) Lemma \ref{I}(2). So $R_I$ has a conormed multiplicative $K$-basis $B = E_B = \{ 1_{\mathbf{n}} \mid \mathbf{n} \in T \} \cup \{ 1_{A_\alpha} \mid \alpha \in I \} \cup \{ 1_{K^T} \}$, $S_1 = \Soc {R} = K^{(T)}$, $S_2 = S_1 \oplus \bigoplus_{\alpha \in I} 1_{T_\alpha} K$, and $S_3 = R$. Hence $R_I$ has the dimension sequence $(\kappa, \card {I}, 1)$. 

Notice that Construction \ref{H} applied to $R_I$ yields $\rho_1 = \omega$, and for each $n < \omega$, $I_{1,n}$ is the ideal of $R$ generated by the elements $1_{\mathbf{n}}$ where $\mathbf{n} \in T$ has length $\leq n +1$. Moreover, $S_1 = \bigcup_{n < \omega} I_{1,n}$, $\rho_2 = 1$, so $S_2 = I_{2,0}$, and $I_{3,0} = R$.  
\end{example}

\section{Algebras possessing no conormed multiplicative bases}

The $K$-algebras from the class $\mathfrak R _K$ that are of countable type or of socle length~$2$ always posses a conormed multiplicative $K$-basis which consists of idempotents. Examples of $K$-algebras from the class $\mathfrak R _K$ of socle length~$3$ with the same property have been constructed in Example \ref{J} above. However, the question of which of the algebras $R \in \mathfrak R _K$ of socle length~$3$ possess a conormed multiplicative basis remains open.

The question is relevant even for Boolean algebras: Though it is easy to see that all superatomic Boolean algebras of socle length $3$ are well-generated (cf.\ \cite[\S 3.1]{BR}), a recent result from \cite[\S 5]{F} shows \emph{consistency} of existence of a superatomic Boolean algebra $R$ of socle length $3$ which does not posses any conormed multiplicative basis.

\medskip
In this section, we jump one level up in order to construct (in ZFC) for any field $K$ examples of $K$-algebras $R \in \mathfrak R _K$ of socle length $4$ that do not possess any conormed multiplicative $K$-bases. These example are still quite close to countable type: their dimension sequence is $(\aleph_0,\aleph_0,\mathfrak{b},1)$ where $\mathfrak{b}$ is the bounding number (see Definition \ref{defb} below, so in particular $\aleph_0 < \mathfrak{b} \leq 2^{\aleph_0}$). 

Our construction generalizes \cite[Theorem 3.4(a)]{BR}, where an example of a non-well-generated superatomic Boolean algebra of socle length $4$ was constructed. In fact, \cite[Theorem 3.4(a)]{BR}  together with Corollary \ref{CB} already yield the particular case of our Theorem \ref{main1} for $R$ Boolean.  

We start by recalling the definition of the bounding number from \cite{B}:

\begin{definition}\label{defb}
A family of partial functions on $\omega$, $\{ f_\alpha ; \omega \rightarrow \omega \mid \alpha \in J \}$, is said to be \emph{unbounded}, if for each $h: \omega \rightarrow \omega$ there is an $\alpha \in J$, such that the set $\{ n \in \dom(f_\alpha) \mid h(n) < f_\alpha(n) \}$ is infinite.

If an unbounded family of functions consists of total functions, it is called a \emph{total unbounded} family. 

The minimum cardinality of a total unbounded family is called the \emph{bounding number}, and denoted by $\mathfrak{b}$. Clearly $\aleph_0 < \mathfrak{b} \leq 2^{\aleph_0}$.
\end{definition}

The following lemma is a particular instance of \cite[Lemma 3.2(a)]{BR}:  

\begin{lemma}\label{f}
Let  $\{ A_\alpha  \subseteq \omega \mid \alpha < \mathfrak{b} \}$ be an almost disjoint system on $\omega$. Then there exists an unbounded family $\{ f_\alpha ; \omega \rightarrow \omega \mid \alpha < \mathfrak{b}\}$ with 
$\dom(f_\alpha) = A_\alpha$ for each $\alpha < \mathfrak{b}$.
\end{lemma}

Now, we can construct the relevant example:

\begin{theorem}\label{main1}
For any field $K$, there exists a $K$-algebra $R \in \mathfrak{R}_K$ of socle length $4$ with $\lambda_0 = \lambda_1 = \aleph_0$, $\lambda_2 = \mathfrak{b}$ and $\lambda_3 = 1$ such that $R$ possesses no conormed multiplicative basis.
\end{theorem}
\begin{proof} First, we choose an almost disjoint system $\mathcal A = \{ A_\alpha  \subseteq \omega \mid \alpha < \mathfrak{b} \}$ on $\omega$. Let $\mathcal F = \{ f_\alpha : \omega \rightarrow \omega \mid \alpha < \mathfrak{b}\}$ be the unbounded family from Lemma \ref{f}. The $K$-algebra $R$ will be a particular subalgebra of $K^{\omega \times \omega}$ containing $K^{(\omega \times \omega)}$. In order to define its $K$-basis, we introduce the following three types of elements of $K^{\omega \times \omega}$: 

For all $(m,n) \in \omega\times\omega$, we let $e_{mn} = 1_{\{(m,n)\}}$, and for each $m < \omega$, $c_m = 1_{\{m\} \times \omega}$. Moreover, for each $\alpha < \mathfrak{b}$, we let $d_\alpha = 1_{D_\alpha}$, where $D_\alpha = \{ (m,n) \in \omega \times \omega \mid m \in A_\alpha \,\& \, n \neq f_\alpha(m) \}$. 

Let $R$ be the $K$-subalgebra of $K^{\omega \times \omega}$ with the $K$-basis $G = \{ e_{mn} \mid m,n < \omega \} \cup \{ c_m \mid m < \omega \} \cup \{ d_\alpha \mid \alpha < \mathfrak{b}\} \cup \{1_{K^{\omega\times\omega}}\}$. Then $\Soc {R} = \bigoplus_{m,n < \omega} e_{mn}K = K^{(\omega \times \omega)}$. 

The factor-algebra $\bar{R} = R/\Soc {R}$ is a regular $K$-subalgebra of $K^{\omega \times \omega}/K^{(\omega \times \omega)}$ which is semiartinian of socle length $3$, since $\Soc {\bar{R}} = \bigoplus_{m < \omega} (c_m + K^{(\omega \times \omega)})K \cong K^{(\omega)}$ and $\Soc{\bar{R}/\Soc {\bar{R}}} = \bigoplus_{\alpha < \mathfrak{b}} (d_\alpha + \Soc {\bar{R}})K \cong K^{(\mathfrak{b})}$. So $\bar{R} \in \mathfrak R _K$, and $\bar{R}$ has the dimension sequence $(\aleph_0,\mathfrak{b},1)$. 

Clearly $R$ is commutative, and it is regular by \cite[Lemma 1.3]{G}. By the above, $S_1 = \bigoplus_{m,n < \omega} e_{mn}K$, $S_2 = S_1 \oplus \bigoplus_{m < \omega} c_mK$, $S_3 = S_2 \oplus \bigoplus_{\alpha < \mathfrak{b}} d_\alpha K$, and $S_4 = R$. So $R \in \mathfrak R _K$ is semiartinian of socle length $4$, with the dimension sequence $(\aleph_0,\aleph_0,\mathfrak{b},1)$. Notice that $G$ is a conormed $K$-basis of $R$ consisting of idempotents, but $G$ is not multiplicative, as $d_\alpha\cdot c_m + e_{m f_\alpha(m)} = c_m$ for all $m \in A_\alpha$.  

\medskip
Assume that $R$ has a conormed multiplicative $K$-basis $B$. Let $m < \omega$. Then $c_m^2 = c_m = \sum_{i < p} b_i k_i$ where $b_i \in B \cap S_2$ and $0 \neq k_i \in K$ ($i < p$). Then some $b = b_i$ must satisfy that $b \in S_2 \setminus S_1$ and $s(c_m\cdot b)$ is infinite. Also, $b = \sum_{j < q} g_j k_j$ where $g_j \in G \cap S_2$ and $0 \neq k_j \in K$ ($j < q$). As $c_m\cdot c_n = 0$ for all $m \neq n < \omega$, $c_m = g_j$ for some $j < q$, whence $s(c_m) \setminus s(b) = s(c_m) \setminus s(c_m\cdot b)$ is finite. By Lemma \ref{CC}, the non-empty set consisting of all $b^\prime \in B$ such that $s(c_m) \setminus s(b^\prime)$ is finite has a $\preccurlyeq$-minimal element, $b_m \in B$. Since $R$ is regular, we can moreover assume that $b_m$ is an idempotent, so there exists an $i_m < \omega$ such that $b_m(m,q) = 1 = c_m(m,q)$ for all $i_m < q < \omega$.       
               
Define $h : \omega \to \omega$ by $h(m) = i_m$ for each $m < \omega$. Since $\mathcal F$ is unbounded, there exists $\alpha < \mathfrak{b}$ and an infinite subset $Y_\alpha \subseteq \omega$ such that $f_\alpha(m) > i_m$ for each $m \in Y_\alpha$. Of course, $d_\alpha \in R \setminus S_2$ is a finite $K$-linear combination of elements of $B$. Since $\mathcal A$ is an almost disjoint system, the finite combination includes an element $b_\alpha \in B \setminus S_2$ such that the (unique) expression of $b_\alpha$ as a linear combination of elements of $G$ includes $d_\alpha$. Then $b_\alpha\cdot c_m\cdot k_\alpha = d_\alpha\cdot c_m$ for for some $0 \neq k_\alpha$ and for almost all $m \in A_\alpha$. Hence $b_\alpha\cdot k_\alpha (m,f_\alpha(m)) = b_\alpha\cdot b_m\cdot k_\alpha (m,f_\alpha(m))= d_\alpha\cdot c_m (m,f_\alpha(m)) = 0$ for almost all $m \in A_\alpha$. However, the minimality of $b_m$ implies that $b_\alpha\cdot b_m \simeq_R b_m$. Since $R$ is regular, there exists $b^\prime_m \in B$ such that $b_\alpha\cdot b_m\cdot b^\prime_m = b_m$. As $Y_\alpha$ is infinite, we can moreover assume that $m \in Y_\alpha$, i.e., $f_\alpha(m) > i_m$. Then $b_m(m,f_\alpha(m)) = 1$, whence $b_\alpha (m,f_\alpha(m)) \neq 0$, a contradiction.       
\end{proof} 

{\bf AI use declaration:} No AI tools were used for the research presented in this paper.

\end{document}